%% file: main.tex
\documentclass[11pt,a4paper]{article}
\usepackage[T1]{fontenc}
\usepackage[utf8]{inputenc}
\usepackage{mathptmx}
\usepackage{amsmath,amssymb}
\usepackage{graphicx,booktabs,tabularx,array}
\usepackage[margin=1in]{geometry}
\usepackage[numbers,sort&compress]{natbib}
\usepackage{placeins}
\usepackage[colorlinks=true,allcolors=blue]{hyperref}
\hypersetup{pdftitle={Relation-Constrained Energy Landscapes for Persistent Agent States},pdfauthor={Zepei Wang; Yinglong Yu; Jiapeng Yang}}
\title{Relation-Constrained Energy Landscapes for Persistent Agent States:\\ Formation, History-Dependent Transition, and Identifiability}
\author{Zepei Wang$^{1}$, Yinglong Yu$^{1}$, and Jiapeng Yang$^{2}$\\$^{1}$Communication University of China; $^{2}$Microsoft}
\date{}
\begin{document}
\maketitle

\begin{abstract}

Persistent behavior in an LLM agent does not necessarily imply a persistent internal state: information may remain available simply because it stays in context. We study a complementary question---how an explicit persistent state can be generated, dynamically maintained, and tested for information about an independent future. We introduce a relation-constrained stochastic state module in which complete configurations arise from locally specified compatibility and competition relations rather than from a complete runtime state label. Accumulated history reshapes the configuration's constrained stability and produces stage-dependent transition effects: instantaneous modulation advances departure and entry into a new configuration, whereas retained slow history advances controlled return, consistently across 124 paired sources. On independent held-out futures, the complete state readout reduces absolute Brier loss by 0.01097 relative to configuration identity and dwell age across 380 commonly evaluable branches. A separate out-of-fold attribution shows that the slow coordinate adds no resolved short-horizon information once the current continuous configuration is observed. Together, the results distinguish state formation, historical modulation, and current-state information within a single dynamical framework, providing a testable persistent-state module for agent systems.

\end{abstract}

\begin{center}\begin{minipage}{0.94\linewidth}\centering
\includegraphics[width=\linewidth]{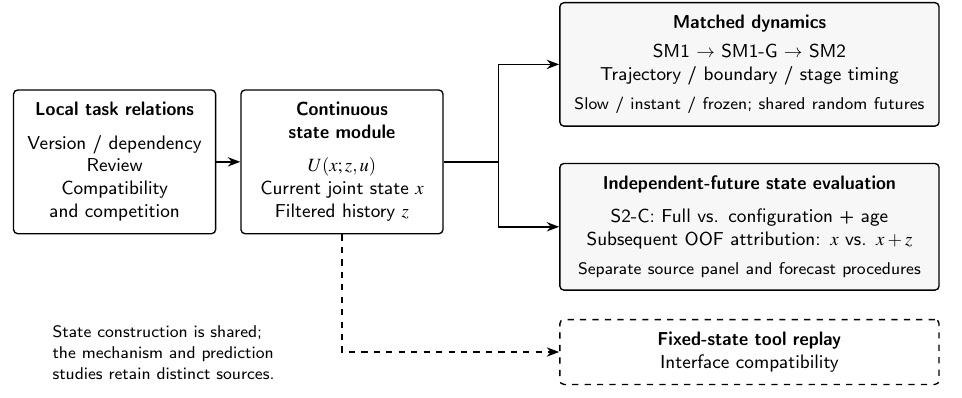}
\par\vspace{3pt}\small\textbf{Study overview.} Local relations form joint configurations; slow history shifts constrained stability; matched interventions resolve transition stages; independent futures test state information.
\end{minipage}\end{center}

\clearpage

\section{Introduction}

Persistent behavior across agent steps does not necessarily imply a persistent internal state. In language-model agents, information may remain available because it stays in context. Replay pairing tests this distinction by comparing trajectories with and without a plan in their history \cite{ref36}. This distinction motivates an explicit persistent-state mechanism whose formation, historical dependence, and information about an independent future can be evaluated separately.

Agent architectures have made persistent internal variables increasingly explicit. AgentSociety represents emotions, needs, motivations, and cognition as components of agent behavior \cite{ref20}, while Sentipolis maintains continuous affective coordinates through memory coupling and dual-timescale dynamics \cite{ref8}. Memory-based architectures record and retrieve prior experience \cite{ref37}. Replay-based work on plan persistence adds a measurement concern: context-resident information can sustain apparently stateful behavior without an independently maintained state representation \cite{ref36}.

A second line of work supplies infrastructure for agent simulation at scale. YuLan-OneSim, OASIS, MIDSim, and S-Researcher support social interaction, persistent profiles or memory, environments, and tool-based workflows in different settings \cite{ref28,ref19,ref17,ref29}. These platforms establish ways to instantiate and study agents in complex environments. They leave room for a lower-level account of how an internal state itself forms and how its consequences can be validated.

Established dynamical ideas provide tools for that account. Attractor and metastable models describe persistent configurations \cite{ref11,ref3}; fast--slow dynamics show how accumulated history can reshape stability \cite{ref2,ref16}; stochastic first-passage theory characterizes residence and transition \cite{ref9,ref15}; and kinetic-state methods motivate testing state representations through their consequences for future dynamics \cite{ref4,ref14}. Across these lines of work, the joint problem is to generate a state from local relations, explain how history changes its transitions, and test whether the resulting configuration informs an independent future beyond coarse state identity and dwell age.

We address this problem with an agent-facing relation-constrained stochastic state module. It maintains a continuous configuration across steps and evolves from task-visible inputs and public history. Locally specified compatibility and competition relations provide a structural prior without supplying a complete configuration label or endpoint at runtime. The joint configuration arises through the continuous dynamics; accumulated history then modulates its stability and transition path. Independent future tests assess what information the resulting state carries.

The study makes three contributions. First, it shows how complete agent-state configurations can arise from local compatibility and competition relations. Second, it resolves the effects of slow history by transition stage: instant modulation advances forward departure and entry, whereas retained slow history advances controlled return. Third, it shows that a complete state readout predicts an independent future beyond configuration identity and dwell age, while a separate attribution analysis finds no resolved short-horizon gain from adding the slow coordinate after observing the current fast configuration. Together, these results distinguish state formation, historical modulation, and current-state information within one mechanism.

\section{Related Work}

\subsection{Attractor states and landscape dynamics}

Hopfield's~\cite{ref11} energy-based networks connected state representation to attractor dynamics. Rabinovich et al.~\cite{ref21} showed how winnerless competition and heteroclinic sequences can produce transient cognitive itineraries. Rigotti et al.~\cite{ref22} described attractor concretion in context representation, and Salzman and Fusi~\cite{ref25} characterized mental state as a task-dependent joint representation. Watanabe et al.~\cite{ref31} estimated neural energy landscapes from empirical distributions, while Hudson et al.~\cite{ref13} linked recovery of consciousness to metastable activity states. Reviews by Brinkman et al.~\cite{ref3} and Rossi et al.~\cite{ref24} distinguish dwell, escape, coordination, and transient organization in neural dynamics.

This literature treats states as dynamical configurations rather than labels alone. Our model asks whether public local relations can generate such a configuration in an agent module and govern its persistence and change.

\subsection{Slow variables, landscapes, and transition dynamics}

Fast-slow stochastic systems~\cite{ref2} show how a slowly evolving variable can alter the stability and transition times of a faster state. In cognitive and neural models, slow activity retains information from preceding dynamics and modulates metastable dwell and transition times \cite{ref16}. Landscape studies further connect stability, barriers, fluctuations, and first-passage behavior through Kramers escape theory~\cite{ref9,ref15} and Freidlin-Wentzell large-deviation theory~\cite{ref7}.

We apply this principle to a state space organized by local compatibility and competition relations. Continuous dynamics form joint configurations from those relations. Slow history changes the interaction structure through $g(z)$, allowing us to trace the constrained stability boundary $\alpha_c(z)$. We then measure departure, arrival, commitment, and controlled return under matched stochastic futures. A separate held-out evaluation tests whether the continuous state predicts behavior beyond coarse configuration and dwell age.

\subsection{Kinetic state recovery and independent-future evaluation}

Kinetic-state methods distinguish geometric clusters from states defined by their dynamics. Chodera et al.~\cite{ref4}, Chodera and Noé~\cite{ref5}, and Husic and Pande~\cite{ref14} developed validation principles for Markov state models and kinetic coarse-graining. Transition Path Theory uses committors and reactive flux to describe paths that occupancy alone cannot recover. Niemann et al.~\cite{ref18} examine reduced dynamics and Koopman representations; Helfmann et al.~\cite{ref10} extend transition-path analysis to driven and finite-time systems; and Suárez et al.~\cite{ref26} show that state and correlation observables need not determine path observables. These results motivate independent futures and explicit event definitions.

We test a prespecified state representation against an independent future. Conditional on configuration and continuous dwell age, S2-C asks whether the concrete continuous state adds information about persistence within a fixed synthetic panel and reference class.

\subsection{Persistent state in agent systems}

Explicit state and agent infrastructure answer different questions. AgentSociety and Sentipolis specify persistent behavioral or affective variables \cite{ref20,ref8}; Generative Agents stores and retrieves experience for reflection and planning \cite{ref37}; replay pairing tests whether an agent's plan signal survives removal from context \cite{ref36}. YuLan-OneSim, OASIS, MIDSim, and S-Researcher provide settings for social interaction, simulation, and task workflows \cite{ref28,ref19,ref17,ref29}. The present work uses an explicit state module to examine formation, transition, and independent-future information within one controlled mechanism.

The state module is evaluated in its own dynamical setting before its readout is passed through a separate tool-agent workflow. This distinguishes evidence about the state mechanism from evidence that it can be connected to agent execution.

\subsection{Mechanism validation in generative agent simulations}

Recent work on generative agent simulations emphasizes interventions alongside reproduced behavioral patterns. CAMO~\cite{ref34} uses counterfactual interventions to probe links between micro-level behavior and macro-level outcomes. Zhao et al.~\cite{ref35} distinguish pattern reproduction from mechanism plausibility, while Cross et al.~\cite{ref6} test generative agent-based models through interventions and predictions beyond their construction data.

We apply this validation logic to internal-state dynamics. Local relations are tested for state formation, a constrained boundary characterizes stability, matched interventions measure stage-specific transition effects, and an independent future tests the information in the resulting state. Each analysis addresses a different claim about the same model.

\section{Model and Methods}\label{sec:model}

\subsection{Relation-constrained state construction}

We define the primary state as

\begin{equation}S_t=(x_t,z_t,t,\mathcal H_t).\label{eq:state}\end{equation}

Here $x_t\in\mathbb R_+^6$ is the continuous fast configuration, $z_t$ is filtered slow history, $t$ is the integration clock, and $\mathcal H_t$ contains only public history available by time $t$. The coordinates describe different aspects of the state: $x_t$ gives the current joint configuration, whereas $z_t$ modulates the stability landscape through which it evolves.

Six candidate components occupy three slots. Public rules for versions, dependencies, updates, and reviews define compatible edges $E_+$ and competing edges $E_-$. For direction input $u$, the energy is

\begin{equation}\begin{aligned}U(x;z,u)={}&\sum_i\left(\frac{x_i^2}{2}+\frac{x_i^4}{4}\right)-\frac{g(z)}{2}\sum_{(i,j)\in E_+}x_ix_j+\kappa\sum_{(i,j)\in E_-}x_ix_j-u^\top x.\end{aligned}\label{eq:energy}\end{equation}

The relation graph is a structural prior. It specifies pairwise interactions, while the continuous dynamics determine which complete configuration is realized. Candidate intensities are neither probabilities nor truth values.

The operational categories in this testbed are version, dependency, and review, each with two candidates (Table~\ref{tab:ontology}). A joint configuration specifies one candidate in each category. The six-dimensional representation therefore describes the participation of candidate components in a joint working configuration, while the decoded bundle gives its categorical identity. This makes a distinction between a component becoming active and a complete configuration being available for downstream handling. A partial configuration can retain activity in two categories while leaving the third unresolved.

\begin{table}[!htbp]\centering\small
\caption{Operational meaning of the six candidate components. The categories and labels are supplied by the relation-construction specification.}\label{tab:ontology}
\begin{tabularx}{\linewidth}{p{2.1cm}p{2.4cm}X}\toprule
Slot & Candidates & Role in a complete configuration\\\midrule
Version & V1, V2 & Identifies the selected version component.\\
Dependency & DA, DB & Supplies a dependency component compatible with the other selected components.\\
Review & R1, R2 & Supplies the review component admitted by the local relation rules.\\\bottomrule
\end{tabularx}
\end{table}

Three binary-choice slots define eight nominal tuples before compatibility constraints are applied. The relation graph determines which tuples are admissible; the trajectory determines the configuration reached under a given preparation history. For example, the recorded G1 releases are V1--DA--R2 after H1 and V2--DB--R2 after H2. The review candidate is shared, whereas the version and dependency components differ. These tuples identify the working configurations used in the controlled testbed. The six-candidate instance allows this joint selection problem to be examined with explicit continuous coordinates and tractable stability calculations.

The numerical state is maintained outside the language model. Its inputs are the specified task-visible cues and history drive, and its readout is a configuration that an agent-facing interface can receive. The scientific experiments evaluate this persistent-state component. A separate replay bridge establishes that its readout can be transmitted through a native tool workflow. The bridge and the dynamical experiments have distinct execution paths, as detailed in Supplement~\ref{supp:bridge}. This organization identifies where the state resides and which process updates it, while leaving online feedback from tool outcomes as a subsequent integration problem.

The terms of Eq.~\eqref{eq:energy} have complementary roles. The local term $V_i(x_i)=x_i^2/2+x_i^4/4$ has its minimum at zero and increasingly penalizes large participation intensities. Compatible co-activation lowers the energy through the negative pairwise term; competing co-activation raises it through the positive term. The linear input biases the currently presented candidates. Thus the structural prior is carried by the pairwise relation specification, and the realized configuration is selected by the resulting dynamics. The complete-bundle checks in Section~\ref{sec:results} concern this graph-conditioned construction.

\subsection{Fast--slow dynamics and constrained stability}

Slow history follows

\begin{equation}\tau_z\dot z=\ell-z,\qquad g(z)=2-\tfrac12z,\label{eq:slow}\end{equation}

where $\ell$ is the public-history drive. The fast state follows the stochastic dynamics

\begin{equation}dx_t=-\nabla_xU(x_t;z_t,u_t)\,dt+\sqrt{2D}\,dW_t,\qquad \tau_z\dot z=\ell-z.\label{eq:sde}\end{equation}

The constrained state space is $\mathbb R_+^6$. A complete decoded configuration selects one candidate in each slot and satisfies the public relation rules. The active set used in equilibrium analysis is the support of a deterministic stationary configuration. We characterize its local stability with active-face Hessian and inactive-coordinate KKT conditions; a loss of inactive-coordinate feasibility defines the constrained branch boundary. Numerical integration uses the projected update

\begin{equation}x_{t+\Delta t}=\Pi_{\mathbb R_+^6}\!\left[x_t-\nabla_xU(x_t;z_t,u_t)\Delta t+\sqrt{2D\Delta t}\,\xi_t\right].\label{eq:em}\end{equation}

The history filter has the explicit solution
\begin{equation}
z_t=e^{-(t-t_0)/\tau_z}z_{t_0}
+\frac{1}{\tau_z}\int_{t_0}^{t}e^{-(t-s)/\tau_z}\ell_s\,ds.
\label{eq:history_filter}
\end{equation}
For a constant drive $\ell_0$ over an interval, this reduces to $z_t=\ell_0+(z_{t_0}-\ell_0)e^{-(t-t_0)/\tau_z}$. The current drive and the accumulated history are therefore distinct model quantities: $\ell_t$ specifies the drive at time $t$, and $z_t$ retains an exponentially weighted contribution from preceding drive values. Finite-rate, instantaneous, and frozen implementations differ in how that contribution is updated after the common branch point. With finite-rate updating, preceding input can continue to affect the coupling when a new cue arrives.

Writing $Q_+(x)=\sum_{(i,j)\in E_+}x_ix_j$, the existing energy gives
\begin{equation}
\frac{\partial U}{\partial z}=\frac{1}{4}Q_+(x).
\label{eq:history_energy}
\end{equation}
An increase in $z$ therefore weakens the energetic support for compatible co-activation at a fixed configuration. The change in a particular branch's critical cue also depends on its constrained equilibrium coordinates. Continuation measures that branch-specific consequence. This separates the known coupling rule $g(z)$ from the stability boundary obtained by solving for the configuration under that rule.

For fixed $z$ and $u$, let $x^*$ denote a candidate equilibrium, and let $I=\{i:x_i^*>0\}$ be its active set. With $r_i=\partial_i U(x^*;z,u)$, the first-order constrained conditions take the form
\begin{equation}
x_i^*\geq 0,\qquad r_i\geq 0,\qquad x_i^*r_i=0.
\label{eq:kkt_conditions}
\end{equation}
Hence $r_i=0$ on the active coordinates, while an inactive coordinate can have a positive one-sided gradient. The checks also evaluate the Hessian restricted to the active face,
\begin{equation}
H_I=\left[\partial_i\partial_j U(x^*;z,u)\right]_{i,j\in I}.
\label{eq:active_hessian}
\end{equation}
Positive inactive gradients penalize entry of previously absent candidates, and a positive-definite $H_I$ supplies local curvature against perturbations of the active candidates. Together, these strict tests establish a local constrained minimum. They provide the two diagnostic channels used in the reported stability analysis, following the standard constrained-optimality framework~\cite{ref38}.

Along the continued A branch, write $x_A^*(z,\alpha)$ for the equilibrium under the cue family indexed by $\alpha$. The inactive-coordinate margin is
\begin{equation}
m_A(z,\alpha)=\min_{j\notin I_A}\partial_j U\bigl(x_A^*(z,\alpha);z,u(\alpha)\bigr).
\label{eq:margin}
\end{equation}
The reported critical cue is the first boundary at which this margin reaches zero along the tracked branch, while its active-face Hessian remains positive. The branch can therefore lose resistance to entry of an inactive candidate before it loses curvature within the currently occupied face. This is the specific meaning of the constrained stability boundary $\alpha_c(z)$ used below.

The stability calculation and the runtime update have separate roles. The projected Euler--Maruyama step in Eq.~\eqref{eq:em} advances the noisy trajectory and enforces nonnegative coordinates. The KKT calculation characterizes stationary configurations and supplies cue values for the subsequent intervention. A trajectory can fluctuate inside a decoded configuration, leave it, or reach another configuration between these stationary reference points. With history and inputs evolving, $U(x;z,u)$ is an instantaneous effective landscape whose parameters change along the trajectory.

A decoded bundle groups together continuous configurations that share the same component-level identity. Within that group, the magnitudes of participation can still differ. The fast drift depends on those magnitudes through both the local nonlinear response and the pairwise interactions. Consequently, a configuration label and its dwell age need not specify the forces acting at the observation point. This is the model-level reason to compare a concrete-state forecast with a reference based on identity and age.

For a smooth test function $\varphi(x,z)$ at an interior point of the nonnegative state space, the stated dynamics have the instantaneous generator
\begin{equation}
\mathcal L_t\varphi=-\nabla_xU(x;z,u_t)\cdot\nabla_x\varphi
+D\,\Delta_x\varphi+\frac{\ell_t-z}{\tau_z}\partial_z\varphi.
\label{eq:generator}
\end{equation}
This expression describes the local expected evolution of a state-dependent observable. It displays how the current configuration, the retained slow condition, and the future input jointly determine subsequent dynamics. Boundary behavior in the numerical experiments is supplied by the projected update. The generator follows directly from the stated continuous dynamics in the interior. It also makes the predictive question precise: a coarse description can be useful while leaving variation in the future dynamics that a concrete configuration resolves.

\section{Experimental Setup}\label{sec:setup}

\subsection{Synthetic panel and numerical settings}

The controlled synthetic panel comprises three fixed relation graphs (G1--G3), which vary public compatibility and competition edges among the same six candidates. Two public histories (H1 and H2) provide formation inputs. The formation ledger spans three graphs, two histories, and two numerical layers; the stochastic transition panel uses 128 fixed source IDs. The four evaluations address state formation, constrained stability, stage-specific transition, and independent-future information. Table~\ref{tab:parameters} gives the numerical choices.

\begin{table}[!h]\centering\small
\caption{Model parameters and numerical settings.}\label{tab:parameters}
\begin{tabular}{ll}\toprule Quantity & Fixed value\\\midrule
Candidates / slots & $6/3$\\ $g(z)$ & $2-0.5z$\\ $\kappa$ & $4$\\ $\tau_z$ & $20$\\
$x(0),z(0)$ & $0,0$\\ Diffusion $D$ & $0.02$\\ Stochastic intervention sources & 128 fixed IDs\\
Main step $\Delta t$ & 0.00125\\ Sensitivity step $\Delta t$ & 0.0025\\
Integrator & Projected Euler--Maruyama\\\bottomrule\end{tabular}\end{table}

The main projected Euler--Maruyama layer uses $\Delta t=0.00125$ and the sensitivity layer uses $\Delta t=0.0025$. Within a source, all intervention arms share the fast state and Brownian mother stream. Each coarse increment sums its two paired fine increments. The integration clock is distinct from the task-facing operation clock.

The formation, continuation, transition, and prediction records have different units of observation. Table~\ref{tab:study_units} separates those units. In particular, a second integration layer reuses the coupled random stream of the same source; it checks numerical sensitivity and does not double the number of independent sources. Likewise, multiple forecast paths estimate a probability for one branch and do not constitute additional source mothers. The held-out prediction panel is a parallel evaluation of the representation, rather than an additional outcome measure on the SM2 sources.

\begin{table}[!htbp]\centering\small
\caption{Evaluation records and their observational units. Each row retains its own denominator.}\label{tab:study_units}
\begin{tabularx}{\linewidth}{p{2.4cm}p{4.0cm}X}\toprule
Evaluation & Record & Unit and purpose\\\midrule
Formation & 3 graphs $\times$ 2 histories $\times$ 2 layers & 12 deterministic integrations; realized endpoints.\\
Local stability & 20 bundle--coupling checks & 10 graph-specific bundle cases at two $g$ levels.\\
Continuation & 101 checked $z$ values; 25 diagnostics & Parameter locations; constrained A-branch boundary and selected coexistence checks.\\
SM1 / SM2 & 128 source IDs in each intervention & Source-paired trajectories; event analysis conditional on committed-A entry.\\
S2-C & 192 mothers, 384 planned branches & 380 common evaluable branches; independent-future prediction.\\
Attribution & Same 380 complete branches & Four source-level folds; incremental learned-readout comparison.\\\bottomrule
\end{tabularx}
\end{table}

\subsection{Stability and transition interventions}

We first enumerate valid complete bundles and check strict KKT records at $g=1.5$ and $g=2.0$. We then continue the A branch over $z\in[0,1]$ to locate the critical cue $\alpha_c(z)$. An initial matched intervention (SM1) established trajectory separation under its original cue; the continuation (SM1-G) and reverse preflight fixed the forward and return cue amplitudes before the stage-resolved stochastic intervention (SM2): $\alpha^*=7.715229401757$ and $\beta^*=7.715319688972$.

The input schedule is A cue on $[0,4)$, neutral hold on $[4,8)$, B cue on $[8,12)$, and neutral hold on $[12,16)$. At $t=16$, $R_N$ remains neutral, while controlled return $R_A$ applies an A cue on $[16,20)$ and returns to neutral on $[20,24]$. The slow, instant, and frozen arms in Table~\ref{tab:arms} share source IDs, fast state, direction input, Brownian futures, and event decoder; only the slow-variable implementation changes.

\begin{table}[!h]\centering\small
\caption{Matched slow-variable interventions.}\label{tab:arms}
\begin{tabularx}{\linewidth}{p{1.2cm}p{5.4cm}X}\toprule Arm & Slow-variable implementation & Interpretation\\\midrule
Slow & $\tau_z\dot z=\ell-z$ & Finite-rate history\\
Instant & $z(t)=\ell(t)$ & Immediate mapping\\
Frozen & $z(t)=z_8$ & No post-branch update\\\bottomrule\end{tabularx}
\vspace{2pt}\parbox{\linewidth}{\footnotesize All arms share $x_8$, direction input, Brownian increments, source ID, and event decoder.}
\end{table}

The decoder distinguishes A formation and commitment, first A exit $T_{\mathrm{exitA}}$, first complete B appearance $T_{\mathrm{firstB}}$, B commitment $G_B$, first complete A return $T_{\mathrm{returnA}}$, and A recommitment $G_{A,\mathrm{return}}$. A valid transition source must have formed and committed A before the B cue. We report event times conditional on that entrance, keeping full-source counts separate. Boundary exit alone is not B commitment, and box-level return is not complete A return. The Supplement provides exact event predicates and corrected SM1 denominators.

Let $\chi_A(t)$ and $\chi_B(t)$ denote the recorded predicates for a complete A and a complete, unique B configuration, respectively. They are evaluated by the common configuration decoder. With the committed-A entrance predicate $E_A$ satisfied before the B phase, the event definitions are
\begin{align}
T_{\mathrm{exitA}}&=\inf\{t\geq8:\chi_A(t)=0\}, &
T_{\mathrm{firstB}}&=\inf\{t\geq8:\chi_B(t)=1\},\label{eq:forward_events}\\
G_B&=\mathbf{1}\{\chi_B(t)=1\text{ throughout }[12,16]\},\label{eq:commit_event}\\
T_{\mathrm{returnA}}&=\inf\{t\geq16:\chi_A(t)=1\}\quad (R_A),\label{eq:return_event}\\
G_{A,\mathrm{return}}&=\mathbf{1}\{\chi_A(t)=1\text{ throughout }[20,24]\}\quad (R_A).
\label{eq:recommit_event}
\end{align}
These expressions describe the event semantics; the observations are evaluated on each archived integration grid. The entrance predicate requires complete A formation and its maintenance through the neutral hold before the B cue. An unsuccessful entrance has an undefined conditional A-exit time. A source that exits A and reaches B still has to maintain B through the hold to satisfy $G_B$. Return and recommitment impose the corresponding requirements after the controlled A cue.

The event definitions preserve the temporal structure of state revision. A brief departure can produce an exit event without completing a revision. A first B appearance can be followed by loss of B during the neutral hold. Conversely, a retained B configuration can respond differently to the subsequent A cue depending on the accumulated slow condition. Measuring each stage preserves these possibilities instead of assigning one success label to the entire trajectory. The neutral branch $R_N$ provides the finite-window comparison for the cue-driven return branch $R_A$.

At the branching intervention, source pairing holds the inherited $x_8$ and the subsequent directional input fixed across slow implementations. The slow equation is then changed while the random increments remain coupled. For the doubled step size, the construction is
\begin{equation}
\Delta W^{\mathrm{coarse}}_k=\Delta W^{\mathrm{fine}}_{2k}+\Delta W^{\mathrm{fine}}_{2k+1}.
\label{eq:coupled_increment}
\end{equation}
Consequently, the two numerical layers compare discretizations of a shared underlying random realization. The reported paired orders quantify how changing the slow implementation affects event timing under those matched futures.

\begin{figure}[!htbp]\centering
\includegraphics[width=0.96\linewidth]{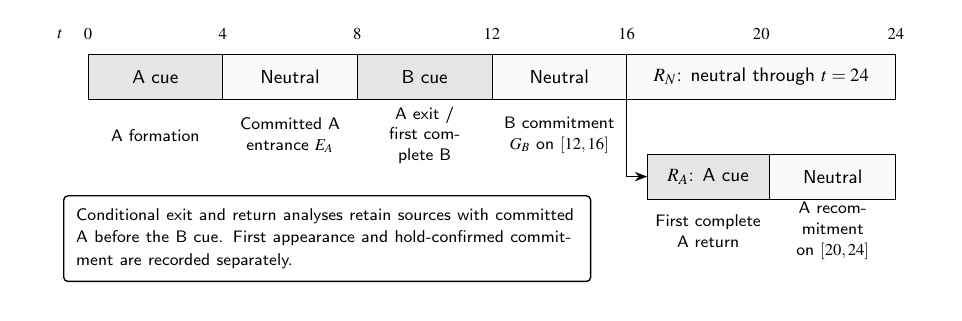}
\caption{Input schedule and complete-state event definitions. The schematic shows the common preparation and forward phases, followed by neutral and controlled-return futures. A complete appearance is distinguished from hold-confirmed commitment; the diagram represents the protocol, not a sampled trajectory.}\label{fig:protocol}
\end{figure}

\subsection{Independent-future data, readouts, and metrics}

The parallel S2-C panel has 192 planned source mothers, each with neutral (N) and update (U) future branches. Its matching key fixes graph, prompt, presentation duration, future context, and bundle. The primary comparison evaluates a simulation-based Full state readout against Config+Age, implemented as AgeNeighbourMixture, which selects eligible historical snapshots nearest in continuous dwell age without using the future outcome. Full and reference forecasts use separate prediction streams; an independent validation stream supplies the outcome fraction. Each branch uses 256 Full paths, 256 reference paths, and 64 validation paths at each numerical layer. Four unavailable reference cells are excluded from both methods, leaving 380 commonly evaluable branches.

For forecast probability $p$ and independent validation-event fraction $q$, the absolute Brier loss is
\begin{equation}
B(p,q)=q(1-p)^2+(1-q)p^2.
\end{equation}
The primary estimand is the source-equal, context-equal difference $\Delta_B=B_{\mathrm{Config+Age}}-B_{\mathrm{Full}}$ on the common mask, with N/U branches kept paired. A complete-pair mask is a sensitivity analysis. Separately, a four-fold source-level out-of-fold attribution compares learned $x$-only and $x{+}z$ fractional-logistic readouts on the same 380 branches. Both use identical public-context indicators, training-fold standardization, and fixed $L_2$ penalty of 1; the second adds only $z$. The two prediction settings have separate readout models and are scored within their respective contrasts.

The prediction target is a branch-specific persistence event evaluated on the four-unit future window. Let $Y_{i,b}^{(k)}\in\{0,1\}$ denote its outcome on validation path $k$ for mother $i$ and future type $b$. The archived validation fraction is
\begin{equation}
q_{i,b}=\frac{1}{64}\sum_{k=1}^{64}Y_{i,b}^{(k)}.
\label{eq:validation_fraction}
\end{equation}
The two forecast procedures estimate the probability of the same event on that branch; they differ in the information used to initialize their forecast paths. Event fractions are retained as probability targets rather than thresholded into one deterministic answer per mother. This preserves the uncertainty arising from the random future and permits a proper probability-score comparison~\cite{ref39}.

Independent future generation controls the relation between a forecast and its validation noise. The tested object is an explicitly maintained state in a known dynamical model. The relevant operational criterion is whether its readout improves prediction of the declared event when compared with the matched reference. The attribution analysis addresses a narrower question within a learned predictor: the marginal usefulness of adding one recorded coordinate on the same source panel.

The Full forecast uses the concrete state at the evaluation point to initialize its future simulations. AgeNeighbourMixture represents uncertainty about that concrete state by drawing on permitted historical snapshots matched on graph, prompt, presentation duration, future context, bundle, and nearby dwell age. The reference therefore retains substantial task context. The comparison asks whether conditioning on the actual continuous state improves the forecast over this matched configuration-and-age representation. Both forecasts are evaluated against the same branch outcome, obtained from the independent validation stream.

There are three different uses of future data. The Full forecast paths estimate a probability from the concrete initial state. Reference forecast paths estimate a probability from the eligible mixture of initial states. Validation paths supply the independent event fraction $q$. For the later learned attribution, training-fold validation fractions serve as supervised targets, while the held-out mother's fraction is used only to score its out-of-fold prediction. Keeping both N and U branches of each mother in the same fold preserves this source-level separation.

\begin{figure}[!htbp]\centering
\includegraphics[width=0.96\linewidth]{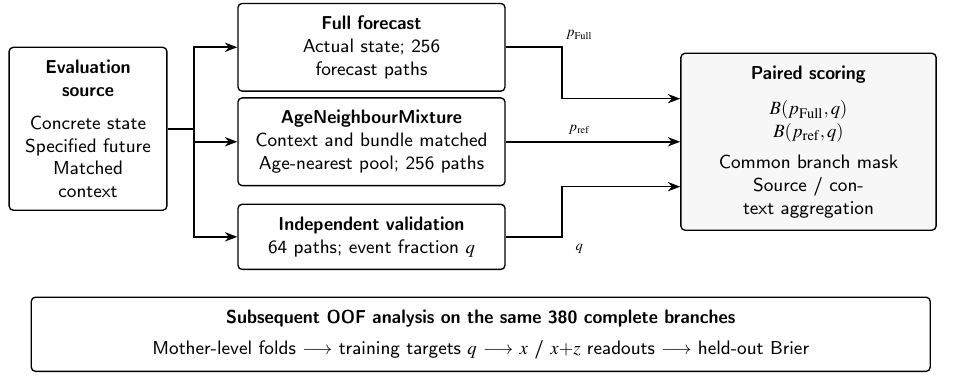}
\caption{Forecast and validation information flow. S2-C estimates Full and reference probabilities on separate simulation streams and scores both against a third validation stream. The subsequent source-level OOF analysis reuses the recorded event fractions for training and held-out scoring on different mothers.}\label{fig:forecast_protocol}
\end{figure}

The scoring identity can be written as
\begin{equation}
B(p,q)=(p-q)^2+q(1-q),\qquad
B(p_a,q)-B(p_b,q)=(p_a-q)^2-(p_b-q)^2.
\label{eq:score_difference}
\end{equation}
The outcome-variability term $q(1-q)$ remains in an absolute loss and cancels in a same-branch method difference. This makes the shared validation fraction and common evaluable mask important parts of the comparison. The 64 validation paths estimate a branch event fraction; the scientific comparison is made between forecasts on that branch, with uncertainty aggregated at the source and context levels.

Four planned branches are unavailable to the reference: three have incomplete initial configurations, and one has an empty eligible mixture pool. Their exclusion from both forecasts leaves 189 N branches and 191 U branches. The primary aggregation first averages the available N/U branch differences within a mother and then weights the 24 context cells equally. If $\mathcal B_i$ denotes the available branches of mother $i$, its paired loss difference is
\begin{equation}
d_i=\frac{1}{|\mathcal B_i|}\sum_{b\in\mathcal B_i}
\left[B(p^{\mathrm{ref}}_{ib},q_{ib})-B(p^{\mathrm{Full}}_{ib},q_{ib})\right].
\label{eq:mother_difference}
\end{equation}
If $\mathcal M_c$ denotes the retained mothers in context $c$, the final contrast is
\begin{equation}
\widehat\Delta_B=\frac{1}{24}\sum_{c=1}^{24}
\frac{1}{|\mathcal M_c|}\sum_{i\in\mathcal M_c}d_i.
\label{eq:context_weighting}
\end{equation}
This weighting gives each context equal influence after averaging the available branches within its source mothers. A complementary analysis requires both branches to be available, retaining 188 mothers and 376 branches. Comparing the two masks checks the sensitivity of the aggregate conclusion to partially observed mother pairs.

The S2-C interval uses the recorded context-stratified Welch calculation. Ten contexts with zero within-context variance contribute zero to its variance estimate; positive-variance contexts supply the estimated uncertainty. The attribution interval uses paired mother resampling of the fixed out-of-fold losses. It describes variation in the observed source-level differences under that fitted analysis. The two intervals accompany different estimands and retain their original construction.

In the learned comparison, the shared predictor contains the six fast coordinates and the same public-context indicators in both arms. The second predictor appends $z$ as its only additional state coordinate. Standardization is fitted within the training folds, and the regularization penalty remains fixed. Thus the comparison holds the predictor family and common features constant while varying slow-coordinate access. Config+Age and $x$-only belong to two forecast families: the former is the simulation-based matched reference, and the latter is a learned readout with fast coordinates and context. Table~\ref{tab:hierarchy} therefore lists evaluated representations rather than a universal ranking of state descriptions.

\section{Results}\label{sec:results}

\subsection{Formation and stability of joint configurations}

Changing local compatibility and competition relations altered the valid complete joint configurations, even though no complete endpoint was specified at runtime. The three fixed graphs admitted 3, 3, and 4 valid bundles, with 6, 6, and 8 strict KKT records, respectively. Deterministic release endpoints also varied with graph structure and public history (Table~\ref{tab:graphs}), providing finite evidence for relation-dependent formation rather than execution of a fixed target template.

\begin{table*}[!htbp]\centering\scriptsize
\caption{Relation graphs, valid bundles, and deterministic formation endpoints.}\label{tab:graphs}
\begin{tabularx}{\textwidth}{p{0.9cm}Xccp{4.8cm}}\toprule
Graph & Positive local relations & \shortstack{Valid\\bundles} & \shortstack{Strict KKT\\records} & Release endpoint at $t=12$\\\midrule
G1 & V1--DA, V2--DB, DA--R1, DA--R2, DB--R2 & 3 & 6 & H1: V1--DA--R2; H2: V2--DB--R2\\
G2 & V1--DA, V2--DB, DA--R1, DA--R2, DB--R1 & 3 & 6 & H1: V1--DA--R2; H2: partial V2/R2 endpoint\\
G3 & V1--DA, V2--DA, DA--R1, DA--R2, DB--R2 & 4 & 8 & H1: V1--DA--R2; H2: V2--DA--R2\\
\bottomrule\end{tabularx}\end{table*}

The 20 strict KKT records cover two checked g levels (1.5 and 2.0) for every valid bundle across the graphs. Each has zero active-gradient norm, a positive inactive-gradient minimum, and positive active-face Hessian eigenvalues; core-boundary checks also pass. The formation ledger contains 12 deterministic prefixes across three graphs, two public histories, and two numerical layers. We record endpoints at t=12 after integrating from x(0)=0; no complete bundle is supplied as a runtime target. The partial G2-H2 endpoint and history-dependent G1/G3 endpoints provide finite evidence of formation.

The G1--G2 contrast is informative because the total number of valid bundles remains three while the reported H2 endpoint changes. In the listed positive relations, DB--R2 in G1 is replaced by DB--R1 in G2. H1 still releases V1--DA--R2, whereas H2 releases a partial V2/R2 configuration in G2. The change therefore concerns which joint configuration is realized under the same named preparation, not simply how many valid combinations exist. G3 admits four complete bundles and releases V2--DA--R2 after H2, showing a second way in which graph structure changes the realized component combination.

The stability and release records answer complementary questions. The strict KKT records identify locally stable complete configurations at the two checked coupling levels; the deterministic integrations show which configurations are reached from the specified zero initial state and preparation histories. The 20 records count graph-specific bundles at two parameter settings, while the 12 integrations count graph--history--layer combinations. In particular, the existence of several stable configurations is compatible with the partial H2 release in G2. The observed formation pattern therefore depends jointly on the admissible relation structure and the preparation pathway.

\subsubsection{Constrained stability analysis}

Slow history shifts the constrained stability boundary of configuration A. Continuation over $z\in[0,1]$ gave

\begin{equation}\alpha_c(0)=7.8166891023,\qquad \alpha_c(1)=6.5261299190.\label{eq:boundary}\end{equation}

At the boundary, an inactive-coordinate KKT gradient triggers loss of feasibility while the active-face Hessian remains positive. The continuation includes 25 diagnostic points at which stable A and B branches coexist; the finite active-set search also identifies feasible index-1 candidates.

The continuation brackets the first loss of A-branch feasibility at 101 checked values of the slow coordinate. The 25 coexistence diagnostics are selected checks within this analysis, rather than additional stochastic samples. Throughout the reported critical crossing, the positive active-face Hessian means that local curvature on the existing face is retained as the inactive-coordinate margin closes. The history effect is therefore localized to the constrained entry condition for an additional candidate. This gives the cue intervention a concrete geometric target and makes the interpretation more specific than a generic change in state stability.

\begin{figure}[!htbp]\centering
\includegraphics[width=0.93\linewidth]{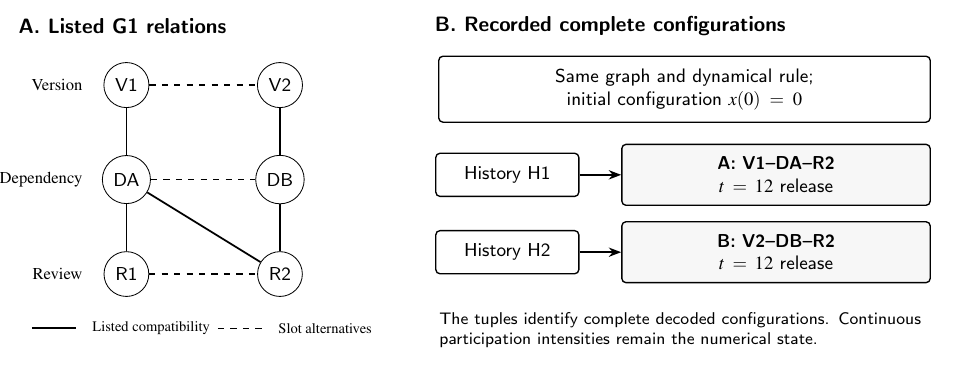}
\caption{Relation-based construction in G1. Solid edges show the positive relations listed in Table~\ref{tab:graphs}; dashed links identify the two alternatives in each slot. The right panel gives recorded G1 release endpoints under H1 and H2.}\label{fig:1}
\end{figure}

\begin{figure}[!htbp]\centering
\includegraphics[width=0.93\linewidth]{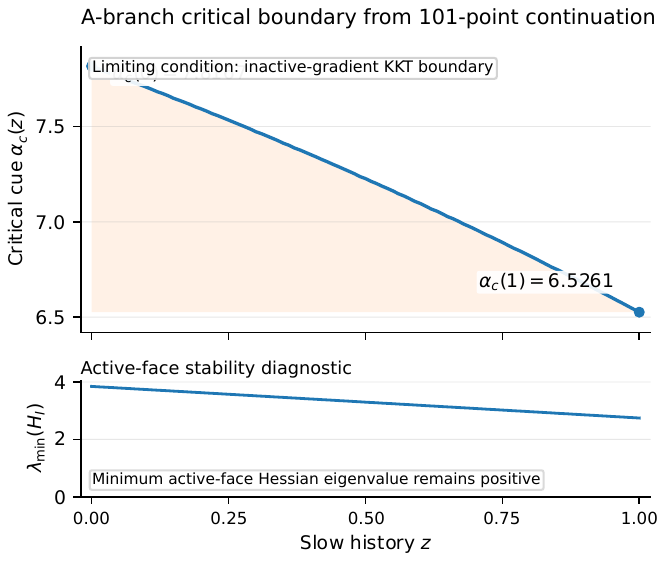}
\caption{Deterministic continuation of the constrained A-branch boundary and its local diagnostics. The curve shows $\alpha_c(z)$ at 101 checked slow-coordinate values; endpoint values are $\alpha_c(0)=7.8166891023$ and $\alpha_c(1)=6.5261299190$. At the boundary, an inactive margin reaches zero while active-face curvature remains positive.}\label{fig:2}
\end{figure}

\subsection{History-dependent transition dynamics}

Slow-history modulation produced a stage-dependent reversal rather than a uniform change in transition speed. Instant modulation advanced departure from A and first B appearance, whereas retained slow history advanced controlled return to A.

\subsubsection{Forward exit, first B appearance, and commitment}

The initial matched intervention produced a useful separation between continuous response and a decoded configuration change. Of 128 SM1 sources, 125 had formed and committed A before the B phase. Although their continuous trajectories separated across slow implementations, the effective A-exit count was $0/125$. Three sources that lacked a committed A entrance are retained as transition-start cases, with details in Supplement~\ref{supp:events}. This observation shows that a change in the continuous configuration can remain inside the same decoded state over the observation window. The later stage-resolved intervention used the boundary-derived cue values fixed before its stochastic evaluation.

SM2 retained 128 source IDs, two numerical layers, three arms, and shared Brownian futures. Each arm and layer had 124 valid A entrances. The complete-chain denominator is 124; B commitment in 128/128 sources is reported separately for the full source set.

\begin{table*}[!htbp]\centering\scriptsize
\caption{Stage-specific SM2 event times by arm and numerical layer. Medians with ranges are shown for 124 valid A entrances in every row.}\label{tab:times}
\begin{tabular}{llccc}\toprule
Layer & Arm & $T_{\mathrm{exitA}}$ & $T_{\mathrm{firstB}}$ & $T_{\mathrm{returnA}}$ in $R_A$\\\midrule
Main & Slow & 8.455 (8.230--9.72375) & 8.683125 (8.4425--9.95375) & 16.58375 (16.375--17.49375)\\
Main & Instant & 8.37875 (8.1975--8.8625) & 8.570 (8.385--9.065) & 16.643125 (16.425--18.040)\\
Main & Frozen & 8.45875 (8.230--9.880) & 8.684375 (8.4425--10.12625) & 16.643125 (16.425--18.040)\\
Sensitivity & Slow & 8.455 (8.230--9.695) & 8.680 (8.4425--9.9275) & 16.585 (16.3725--17.4625)\\
Sensitivity & Instant & 8.3825 (8.1975--8.8625) & 8.570 (8.3875--9.065) & 16.645 (16.4225--18.0675)\\
Sensitivity & Frozen & 8.455 (8.230--9.820) & 8.6825 (8.4425--10.0725) & 16.645 (16.4225--18.0675)\\
\bottomrule\end{tabular}\end{table*}

Instant modulation preceded slow modulation in forward exit and first B appearance for all 124 paired sources.

\subsubsection{Controlled return}

Under controlled return, slow preceded instant and frozen for all 124 paired sources. $R_A$ yielded 124/124 returns with recommitment, whereas $R_N$ yielded 0/124 returns. This reverses the forward timing order: instant modulation advances migration to B, while retained slow history advances controlled return to A. Boundary crossing, commitment, and complete return remain distinct decoder events.

The magnitudes in Table~\ref{tab:times} can also be read relative to cue onset. In the main layer, median exit delays after $t=8$ are 0.455 for slow and 0.37875 for instant; median first-B delays are 0.683125 and 0.570, respectively. After the return cue at $t=16$, the median return delay is 0.58375 for slow and 0.643125 for both instant and frozen. These are onset-adjusted marginal medians obtained from the reported times, while the 124/124 statements describe the direction of source-paired comparisons. The distinction keeps the size of the timing shift separate from the consistency of its direction.

The $R_A$--$R_N$ comparison locates the return result within the imposed cue sequence. Recommitment is observed for every eligible source receiving the return cue, and no complete return is observed in the neutral comparison during the same window. Retained slow history affects the timing of this controlled return. The repeated paired order across both integration layers supports that temporal observation under the archived numerical settings.

\begin{figure}[!htbp]\centering
\includegraphics[width=0.93\linewidth]{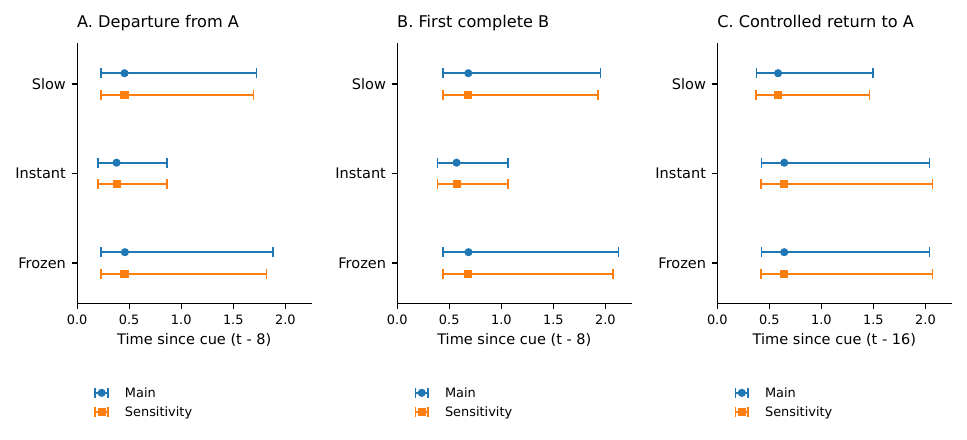}
\caption{Stage-resolved SM2 timing. Points are reported medians and horizontal bars are observed minimum--maximum ranges, not confidence intervals. Times are translated by the fixed cue onset: $t-8$ for departure and first B, and $t-16$ for controlled return. Both numerical layers retain 124 valid A entrances per arm.}\label{fig:3}
\end{figure}

The numerical comparison retains the same source-level timing directions when the integration step is doubled (Table~\ref{tab:sensitivity}). Figure~\ref{fig:3} shows the reported marginal medians and ranges at both resolutions.

\begin{table}[!htbp]\centering\footnotesize
\caption{Paired timing-order checks at the two integration steps.}\label{tab:sensitivity}
\begin{tabularx}{\linewidth}{>{\raggedright\arraybackslash}p{2.2cm}>{\raggedright\arraybackslash}X>{\raggedright\arraybackslash}X}\toprule
Quantity & Main: $\Delta t=0.00125$ & Sensitivity: $\Delta t=0.0025$\\\midrule
Forward paired order & Instant earlier than slow, 124/124 & Same direction, 124/124\\
Return paired order & Slow earlier than instant/frozen, 124/124 & Same direction, 124/124\\
\bottomrule\end{tabularx}\end{table}

\subsection{Dynamic identifiability}

The full state predicts held-out futures beyond configuration and dwell age, but a separate short-horizon attribution does not resolve an additional gain from adding the slow coordinate to the observed fast state. These are different prediction settings, and their contrast motivates the state--history analysis below.

\subsubsection{State information in the two prediction settings}

\begin{table*}[!htbp]\centering\small
\caption{State information and observed absolute Brier loss. Scores from the two prediction settings should be compared only within their respective contrasts.}\label{tab:hierarchy}
\begin{tabularx}{\textwidth}{p{1.9cm}Xp{3.0cm}p{3.4cm}}\toprule
Readout & Information allowed & Role & Status / Brier\\\midrule
Config & Bundle identity & Coarse reference & No separate score\\
Config+Age & Bundle, continuous dwell age, and matched context & S2-C reference & 0.037231\\
$x$-only & Fast coordinates and fixed context & OOF attribution & 0.059272\\
$x{+}z$ & Fast/slow coordinates and same context & OOF attribution & 0.059326\\
Full & Complete state and allowed public context & S2-C state readout & 0.026256\\
\bottomrule\end{tabularx}\end{table*}

The x-only versus x+z contrast is the key attribution comparison. The two prediction settings are distinct: S2-C evaluates Full against Config+Age on a held-out future, whereas the attribution analysis compares learned x-only and x+z readouts.

\subsubsection{Held-out prediction and state attribution}

On the common mask, mean absolute Brier loss was 0.026256 for Full and 0.037231 for Config+Age. The difference was $\Delta_B=0.010974$, with approximate 95\% interval $[0.007171,0.014778]$. A complete-pair sensitivity analysis yielded 0.011240. Supplement S4 gives full precision and the two aggregation masks.

Table~\ref{tab:prediction_masks} reports the primary result alongside the recorded complete-pair sensitivity. Removing the four otherwise evaluable single branches associated with partially available pairs leaves 188 complete mother pairs. The complete-pair estimate remains positive, with its approximate interval also above zero. The direction of the Full--reference difference therefore persists under both aggregation masks. This comparison addresses branch availability within the present panel; it uses the existing source records throughout.

\begin{table}[!htbp]\centering\small
\caption{Full--Config+Age prediction difference under the two recorded aggregation masks. Positive values favor Full; intervals are the original context-stratified approximate intervals.}\label{tab:prediction_masks}
\begin{tabularx}{\linewidth}{Xrrcc}\toprule
Mask & Mothers & Branches & $\Delta_B$ & Approx. 95\% interval\\\midrule
Available common branches & 192 & 380 & 0.010974 & [0.007171, 0.014778]\\
Complete N/U pairs & 188 & 376 & 0.011240 & [0.007353, 0.015126]\\\bottomrule
\end{tabularx}
\end{table}

The reference already conditions on graph, prompt, presentation duration, future context, and bundle before using nearby dwell ages. The gain is thus informative about the concrete state's forecast under a relatively specific coarse comparison. It shows that retaining a realized continuous initial condition can improve the independent-future forecast over averaging across eligible initial conditions with similar coarse descriptions. This is the directly tested operational value of the state representation.

On the same 380 complete branches, the separate learned readouts had mean absolute Brier losses of 0.059272 for $x$-only and 0.059326 for $x{+}z$. The paired difference $\operatorname{Brier}(x)-\operatorname{Brier}(x{+}z)$ was $-0.000054$ (descriptive mother-bootstrap interval $[-0.000208,0.000078]$). This analysis did not resolve a positive incremental short-horizon contribution from $z$.

The simulation-based S2-C contrast compares the complete state with a configuration-and-age reference. The learned attribution contrast measures the incremental value of $z$ after observing $x$. Absolute Brier losses are compared within each prediction setting.

The attribution point estimate is slightly negative, and its interval includes both signs. Its empirical conclusion is therefore the absence of a resolved positive gain from adding $z$ in the fixed learned comparison. The Full--reference comparison supplies the positive result about complete-state forecasting; attribution locates a boundary of the evidence for an individual coordinate. These outcomes support the distinction between modifying a state-generating process and measuring the information supplied by one additional predictor, developed in Section~\ref{sec:discussion}.

\begin{figure}[!htbp]\centering
\includegraphics[width=0.93\linewidth]{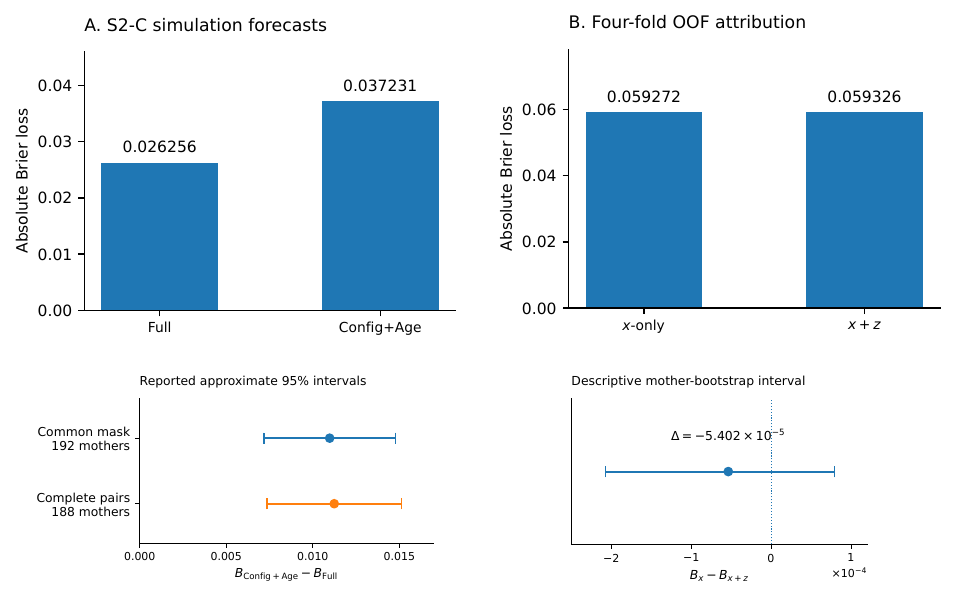}
\caption{Independent-future prediction under two readout procedures. Left: S2-C absolute losses and the reported approximate intervals for common-mask and complete-pair contrasts. Right: learned OOF losses and the descriptive mother-bootstrap interval for adding $z$. Each difference is interpreted within its own forecast setting.}\label{fig:4}
\end{figure}

\FloatBarrier
\section{Discussion}\label{sec:discussion}

\subsection{Mechanistic implications}

The results support a dynamical view of persistent agent state in which formation, stability, and transition are linked by a common mechanism. Local compatibility and competition relations organize complete joint configurations, while slow history reshapes the constrained stability landscape through which those configurations evolve. Matched interventions show a stage-dependent effect: instant modulation advances departure from A and first appearance of B, whereas retained slow history advances controlled return to A. The timing advantage therefore changes with transition stage and preceding history.

This mechanism connects how an internal state is constructed, how its stability changes with accumulated history, and how those changes appear in subsequent transitions. The fast--slow stability principle is inherited from dynamical and cognitive models; here it is embedded in a relation-generated agent state whose formation and transitions can be examined within one dynamical framework. A continuous representation provides coordinates in which internal variation within a decoded configuration can be studied. The present results establish one forecast comparison using those coordinates and a separate intervention effect on stage timing. Proximity to departure, response to perturbation, and return tendency are then concrete candidate properties for further state-based evaluation.

The completed experiments also clarify the role of analysis in constructing a state mechanism. The relation specification defines the admissible interaction pattern, the constrained stability calculation identifies a local geometric response to history, and the stochastic experiment measures event timing under an input chosen from that calculation. Each step makes a different part of the construction explicit. For the present agent-facing instance, this produces an inspectable account of how task-level compatibility is represented dynamically and how history alters its evolution. The contribution combines that state construction with directly evaluated dynamical consequences, while retaining the established fast--slow mechanism as its theoretical basis.

\subsection{State--history decomposition and dynamic identifiability}

The S2-C evaluation demonstrates the predictive value of the complete continuous state relative to a coarse configuration-and-age description. The Full readout achieved lower Brier loss when forecasting persistence under an independent future. Configuration identity identifies the current joint selection, and dwell age records how long it has been maintained; the complete state provides a more detailed description of the configuration being evaluated. The observed improvement therefore establishes a practical benefit of retaining this detail for future-state prediction. Dynamic identifiability is thereby given a concrete empirical meaning: whether a richer description of the current state improves prediction of its subsequent dynamics.

The intervention and attribution analyses clarify the role of slow history in this representation. Changing the slow-variable implementation altered transition timing, with the relative timing advantage reversing between forward migration and controlled return. In the separate four-fold learned-readout analysis, adding $z$ to $x$ and the shared context produced no resolved additional predictive gain over the evaluated horizon. These observations distinguish the influence of history on state evolution from the information it adds at the observation time. A slow variable can have a causal role in state evolution without yielding a detectable predictive increment once the current configuration is observed.

This distinction gives the results a coherent mechanistic interpretation. The fast configuration $x$ describes the system's current dynamical position, while $z$ retains a filtered historical condition that continues to modulate its stability. As the system evolves, historical modulation also shapes the trajectory through which the current configuration is reached. Part of its influence may therefore already be expressed in $x$ and the shared context for the short-horizon persistence event examined here. Historical information can thus be considered both through its accumulated effects on the present configuration and through the continuing action of the slow process. This interpretation connects the observed sensitivity of transition dynamics to history with the small incremental difference in the coordinate-level prediction test.

For agent-state modeling, the central implication is a functional organization of persistence into current configuration and historical modulation. Continuous component intensities describe variation within a decoded joint configuration, while the slow process provides an explicit mechanism through which accumulated history shapes its evolution. Independent-future evaluation then measures the predictive value available from different state descriptions. The resulting framework connects the construction and evolution of persistent state with a quantitative assessment of its future relevance. It provides an explicit state representation whose internal dynamics can be intervened on and whose predictive value can be tested beyond configuration identity and dwell age.

\section{Conclusion and Outlook}

We examined whether an explicit persistent agent state can be formed from public local relations, shaped by accumulated history, and tested through an independent future. In the controlled panel, local relations generated complete joint configurations without a runtime endpoint label, slow history changed constrained stability and reversed the between-arm timing order across forward and return phases, and the complete state readout improved future prediction over configuration identity and dwell age. The separate attribution result locates a useful boundary of that information: after observing the current continuous configuration, the single slow coordinate supplied no resolved additional short-horizon gain. These findings answer the study's formation, transition, and information questions while distinguishing the current state from the history that shaped it.

The evidence comes from a designed relation ontology, a synthetic panel, and one slow-history coordinate. Future work should derive relations from richer agent interactions, test multiple slow processes and longer or perturbed futures, and evaluate the module during online agent tasks. Online integration can then examine how the evolving state readout affects material selection, evidence revision, and tool handling under matched task inputs, with the existing tool-workflow replay serving as an interface prototype. Separating current configuration, slow history, and durable relation structure may also support individualized state-aware agents.

\FloatBarrier\section*{Data and code availability}

Source-level event and prediction records supporting the reported analyses are retained in the project research archive. The Supplement specifies the event decoder, numerical pairing, denominators, and scoring rules.

\typeout{MAIN_END_PAGE=\thepage}

\input{references}
\clearpage

\appendix

\input{supplement}

\end{document}

%% file: supplement.tex
\renewcommand{\thesection}{S\arabic{section}}
\renewcommand{\thesubsection}{\thesection.\arabic{subsection}}
\setcounter{section}{0}
\section{Relation construction and formation records}\label{supp:relations}

The operational ontology and complete-bundle definition are given in Table~\ref{tab:ontology}. The archived formation record contains three graphs, two public histories, and two numerical layers, giving 12 deterministic integrations from $x(0)=0$. Endpoints are read at $t=12$. Every graph-specific valid bundle is checked at $g=1.5$ and $g=2.0$, for 20 strict KKT records in total. The active gradient vanishes, inactive gradients have positive minimum, and the active-face Hessian has positive eigenvalues in these checks.

Table~\ref{tab:graphs} retains all reported complete and partial release endpoints. The panel contains no edge-removal or topology-shuffle conditions. The recorded evidence concerns graph-conditioned formation; no separate necessity estimate for positive or competing edges is substituted for that comparison.

\section{Event semantics and the initial intervention}\label{supp:events}

The cue schedule and complete-event predicates appear in Eqs.~\eqref{eq:forward_events}--\eqref{eq:recommit_event}. They preserve the distinction between complete A entry, exit, complete B appearance, commitment, controlled return, and recommitment. Event observations use the archived numerical grids and the common configuration decoder.

The initial intervention (SM1) uses 128 source IDs, three slow implementations, and two integration layers. Of those sources, 125 formed and committed A before the B phase. Three sources had previously been labeled as A exits despite lacking a committed A entrance. The corrected record retains them as ``transition-start A not established'' and excludes them from the conditional exit set. The effective A-exit count is $0/125$, and there is no eligible return denominator. The correction changes event interpretation only; trajectories, inputs, and random streams remain unchanged.

SM1 and SM2 keep their distinct entrance counts: SM1 has 125 valid committed-A entrances, and each SM2 arm and layer has 124. The SM1 zero count accompanies continuous trajectory separation under its original cue; it is not pooled with the later boundary-derived intervention.

\section{Constrained boundary and stage-resolved intervention}\label{supp:sm2}

The A branch is continued over $z\in[0,1]$ under the specified cue range. First loss of branch KKT feasibility is bracketed at 101 checked $z$ values. The endpoints are $\alpha_c(0)=7.8166891023$ and $\alpha_c(1)=6.5261299190$. At the critical crossing, an inactive-coordinate gradient reaches its KKT boundary while the active-face Hessian remains positive. Twenty-five diagnostic points contain coexisting stable A and B branches.

SM2 uses forward cue $\alpha^*=7.715229401757$ and reverse-preflight cue $\beta^*=7.715319688972$, fixed before its stochastic evaluation. The three slow implementations, fast initial state, directional input, source identity, paired Brownian future, and decoder are specified in Table~\ref{tab:arms}. The main layer has $\Delta t=0.00125$, and the sensitivity layer has $\Delta t=0.0025$; coarse increments sum paired fine increments.

All 128 source IDs enter the full-source descriptions. The complete transition-chain denominator is 124 valid committed-A entrances per arm and layer. Full-source B commitment is $128/128$. In both layers, instant precedes slow in A exit and first B appearance in 124/124 pairs; slow precedes instant and frozen in controlled A return in 124/124 pairs. The controlled branch has 124/124 returns with recommitment, and the neutral branch has 0/124 returns. The event-time ranges and medians remain in Table~\ref{tab:times}.

\section{Independent-future scoring and attribution}\label{supp:prediction}

The source panel contains 192 planned mothers with N and U branches. The matching key fixes graph, prompt, presentation duration, future context, and bundle; the reference uses permitted snapshots nearest in continuous age, requiring at least two replicates. Full and reference forecasts use independent prediction streams, and validation uses a third stream. Each branch receives 256 Full paths, 256 reference paths, and 64 validation paths per numerical layer.

Three branches begin from incomplete configurations, and one has no permissible reference pool. The common mask therefore contains 380 branches: 189 N and 191 U. The primary aggregation averages available N/U values within mother and weights the 24 contexts equally. Its full-precision values are
\begin{align*}
 B_{\mathrm{Full}}&=0.026256322860717773,\\
 B_{\mathrm{Config+Age}}&=0.0372308095296224,\\
 \Delta_B&=0.010974486668904623.
\end{align*}
The context-stratified approximate 95\% interval is $[0.0071710042,0.0147779691]$. Ten zero-variance contexts contribute zero to the variance estimate; the Welch calculation uses positive-variance contexts. The complete-pair sensitivity retains 188 mothers, gives $0.011239630835396903$, and has approximate interval $[0.0073529828,0.0151262788]$. The two masks are displayed together in Table~\ref{tab:prediction_masks}.

The subsequent source-level four-fold attribution uses the same 380 complete branches. It compares fractional-logistic readouts with identical common public-context features and training-fold standardization, with L2 penalty fixed at 1. The $x{+}z$ arm adds only $z$ to the $x$-only specification; its target is the archived validation-event fraction. Full-precision results are
\begin{align*}
 B_x&=0.05927154387645226,\\
 B_{x+z}&=0.05932556834983932,\\
 B_x-B_{x+z}&=-0.00005402447338305337.
\end{align*}
The descriptive paired mother-bootstrap interval is $[-0.0002077530,0.0000783580]$. These fitted OOF scores retain their distinct prediction setting and are compared within the $x$/$x{+}z$ contrast.

\section{Operational bridge}\label{supp:bridge}

The separate native tool bridge uses a fixed-state replay. Its archive contains 120 internally complete requests, 40 completed branches out of 48, and 80 model tool calls. Fourteen responses retain Markdown fences, and one raw response uses an invalid status. The record establishes that a readout can be transmitted through a tool workflow while scientific dynamics and tool execution remain separate. It is not used to estimate the transition or prediction effects in the main experiments.

\section{Reproducibility and record identity}\label{supp:repro}

The underlying evidence records are the corrected SM1 event summary, SM1-G continuation, corrected SM2 event summary and paired comparison, S2-C absolute-loss table and integrated report, and state-attribution outputs. Every reported event count uses the corrected committed-A entrance rule. SM2 preserves source pairing across arms and integration layers; S2-C preserves common masks and independent forecast and validation streams. The expanded mathematical expressions in the main text explain the stated model and scores. They add no trajectories, sources, fitted models, or new intervention conditions.